\documentclass{article}
\usepackage[inner=3.5cm, outer=3.5cm, top=3.5cm, bottom= 3.5cm]{geometry}

\usepackage{amsfonts}
\usepackage{amsmath}
\usepackage{amsthm}
\usepackage{amssymb}

\usepackage[T1]{fontenc}
\newtheorem{thm}{Theorem}[section]
\newtheorem{lem}[thm]{Lemma}
\newtheorem{prop}[thm]{Proposition}
\newtheorem{cor}[thm]{Corollary}

\newtheorem{defn}[thm]{Definition}

\theoremstyle{definition}

\newtheorem{ex}[thm]{Example}

\usepackage[utf8]{inputenc}
\usepackage[english]{babel}
\usepackage[dvipsnames]{xcolor}
\usepackage{pgfplots}
\usepackage{amsfonts}
\usepackage{mathtools}
\usepackage{amsthm}
\usepackage{amssymb}
\usepackage{booktabs}
\usepackage{graphicx}
\usepackage[font=footnotesize]{caption}
\usepackage{float}
\usepackage{sidecap}
\usepackage{enumitem}
\usepackage{verbatim}
\usepackage{bbm}
\usepackage[makeroom]{cancel}
\usepackage{mathalfa}
\usepackage{url}
\pgfplotsset{compat=1.18} 
\usepackage{esint}
\usepackage[colorlinks=true,
    linkcolor=black,
    citecolor=Blue,
    urlcolor=cyan, hypertexnames=false]{hyperref}
\mathtoolsset{showonlyrefs}
\usepackage[title]{appendix}
\usepackage{authblk}
\usepackage[skip=8pt plus1pt, indent=20pt]{parskip}

\DeclareMathOperator{\Div}{div}

\DeclareMathOperator{\diam}{diam}
\DeclareMathOperator{\KK}{\mathbb K}
\DeclareMathOperator{\A}{\mathbb A}
\DeclareMathOperator{\K}{K}

\DeclarePairedDelimiter{\norm}{\lVert}{\rVert}

\DeclareMathOperator{\sgn}{sgn}

\renewcommand{\phi}{\varphi}
\renewcommand{\epsilon}{\varepsilon}

\title{Ricci flow from Reshetnyak surfaces}
\author{Marco Flaim\footnote{Mathematisches Institut (MAI), Universität Bern, marco.flaim@unibe.ch} \ and Andoni Royo Abrego\footnote{Institut Élie Cartan de Lorraine (IECL), Université de Lorraine, andoni.royo-abrego@univ-lorraine.fr}}
\date{}

\begin{document}

\maketitle

\begin{abstract}
    \noindent
    Reshetnyak surfaces, or Alexandrov surfaces with bounded integral curvature, are a natural generalization of Alexandrov surfaces with curvature bounded below or above, and they arise as limits of Riemannian surfaces with uniformly bounded integral curvature. In this paper, we address the existence and uniqueness of Ricci flow starting from compact Reshetnyak surfaces, thereby extending previous results on Alexandrov surfaces. We combine the construction of Topping--Yin for Ricci flows from general Radon measures with recent convergence results for Reshetnyak surfaces by Chen--Li, and use the monotonicity of the $L^1$ norm of the scalar curvature along Ricci flow to obtain the main a priori estimate.
\end{abstract}


\section{Introduction and main results}
A smooth one-parameter family of Riemannian metrics $g(t)$ on a surface $\Sigma$ is called a Ricci flow if it satisfies
\begin{equation*}
    \frac{\partial}{\partial t} g(t) = - 2  \K_{g(t)} g(t) \,,
\end{equation*}
where $\K_{g(t)}$ is the Gauss curvature of $g(t)$. Since the metrics evolve only in their conformal direction, all the metrics $g(t)$ remain within the same conformal class and we may write $g(t) = e^{2u(t)}g$ for some fixed metric $g$ and a family of smooth functions $u(t)$ on $\Sigma$ satisfying the logarithmic-type diffusion equation
\begin{equation}
    \label{eq: RF evol conformal factor}
    \frac{\partial}{\partial t} u(t) = e^{-2u(t)}\bigl(\Delta_{g} u(t) - \K_{g}\bigr) \,.
\end{equation}
Ricci flow is regarded as the most natural analogue of the heat equation for a Riemannian metric, and its well-posedness theory is very well understood for any smooth Riemannian surface. The case where $\Sigma$ is compact is classical and goes back to the work of Hamilton \cite{Hamilton3d} and DeTurck \cite{DeTurck}. If the initial surface is more generally complete with bounded curvature, short-time existence was established by Shi \cite{Shi} and uniqueness by Chen--Zhu \cite{ChenZhu} (see also Kotschwar \cite{Kotschwar}). In \cite{Topping07}, Topping introduced the notion of \textit{instantaneously complete} Ricci flows and establish short-time existence starting from potentially non-complete initial data, requiring only the initial surface to have bounded curvature. Such assumption was later removed by Giesen--Topping \cite{GiesenTopping}, and uniqueness in the class of instantaneously complete Ricci flows was established by Topping \cite{Topping15Unique}.

In analogy with the heat equation, Ricci flow is expected to regularize non-smooth surfaces too. This problem was first considered by \cite{SimonC0}, where he established short-time existence and uniqueness for Ricci flow starting from a $C^0$ Riemannian metric $g$. In this case, the initial data is attained in the sense that
\begin{equation*}
    g(t) \to g \qquad \text{in } \, C^0_{loc}
\end{equation*}
as $t \to 0$. In particular, the Riemannian distance and volume induced by $g(t)$ converge to those induced by $g$. More generally, one is interested in running Ricci flow out of surfaces that do not have a Riemannian structure. The most general result in this direction was recently established by Topping--Yin \cite{TY24,TY24unique}, where the authors showed that given a non-atomic Radon measure $\mu$ on $(\Sigma,g)$, there exists a unique Ricci flow $g(t)$ in the conformal class $[g]$ with volume measure $\mu_{g(t)}$ such that
\begin{equation*}
    \mu_{g(t)} \rightharpoonup \mu \qquad \text{as measures}
\end{equation*}
when $t \to 0$. If the initial data has a richer geometric structure, one would expect stronger convergence along Ricci flow. In particular, if the initial data induces a distance on $\Sigma$, it is reasonable that distances converge as $t \to 0$. In the case of compact Alexandrov surfaces with curvature bounded below, for instance, it was shown by Simon \cite{Simon09,Simon12} and Richard \cite{Richardcanonical} that there exists a unique Ricci flow attaining the initial data in the sense of distance convergence.

In this work we investigate Ricci flow on Reshetnyak surfaces \cite{Resh60I_ORI, Resh60II_ORI}, also known as Alexandrov surfaces with bounded integral curvature \cite{alexandrov1948intrinsic, AlexandrovZalgaller65}. Roughly speaking, these are smooth orientable topological surfaces $\Sigma$ equipped with a Riemannian metric of the form $e^{2u}g$, where $g$ is a smooth Riemannian metric on $\Sigma$ and $u$ is a function in  $L^1(\Sigma,g)$ with a well-defined distributional Laplacian. We refer the reader to Section \ref{sub:Reshetnyak} for the precise definition.
A fundamental property of such metrics is that they induce a canonical distance $d$ on $\Sigma$, as well as an area measure $\A$ and curvature measure $\KK$. Moreover, they fix a unique conformal class in $\Sigma$. Reshetnyak surfaces arise as limits of Riemannian surfaces with uniformly bounded integral curvature and they generalize Alexandrov surfaces with curvature bounded above or below. For instance, they may have isolated points $x \in \Sigma$ of infinite positive or negative curvature, i.e. $\KK(\{x\}) \neq 0$.

Our main existence result, which generalizes previous work of Richard \cite{Richardcanonical} for Alexandrov surfaces with curvature bounded below, asserts the following.
\begin{thm}
    \label{MainTheorem}
    Let $(\Sigma,d)$ be a compact Reshetnyak surface with area measure $\A$ and curvature measure $\KK$. Suppose that $\KK(\{x\}) < 2\pi$ for all $x \in \Sigma$ and let
    \begin{equation}
    \label{eq: max time T}
    T = 
    \begin{dcases}
        +\infty \quad &\text{if } \; \chi(\Sigma) \leq 0
        \\
        \frac{\A(\Sigma)}{8\pi} &\text{if } \; \chi(\Sigma) > 0 \,.
    \end{dcases}
    \end{equation}
    Then there exists a Ricci flow $g(t)$ on $\Sigma$ defined for $t \in (0,T)$ such that, as $t \to 0$,
    \begin{equation*}
        \K_{g(t)} \mu_{g(t)}\rightharpoonup \KK \qquad \text{and} \qquad  d_{g(t)} \to d \ \text{uniformly in $\Sigma \times \Sigma$.}
    \end{equation*}
    Furthermore, the total variation of the curvature satisfies $|\K_{g(t)}|\mu_{g_t}\rightharpoonup |\KK|$ as $t \to 0$.
\end{thm}
Concerning the hypotheses, we highlight that the inequality $\KK(\{x\}) \leq 2\pi$ always holds on surfaces with finite distance. Points satisfying $\KK(\{x\}) = 2\pi$ are precisely conical points with zero cone angle, often called \textit{cusps} (see Example \ref{ex: cusps}). Hence, Theorem \ref{MainTheorem} allows for conical points with infinite curvature, as long as the cone angle is strictly positive.

It follows from the work of Topping--Yin \cite{TY24,TY24unique} that the Ricci flow of Theorem \ref{MainTheorem} is unique within the conformal class associated to $(\Sigma,d)$. In principle, however, there could be Ricci flows in $\Sigma$ belonging to a different conformal class whose Riemannian distance converges to $d$ as $t \to 0$. Indeed, distance convergence alone is not sufficient to ensure uniqueness, see \cite[Theorem 1.5]{TY24}. Our second main theorem asserts that such Ricci flow is unique among all Ricci flows with uniformly bounded integral curvature.
\begin{thm}
    \label{UniquenessTheorem}
    Let $(\Sigma,d)$ be a compact Reshetnyak surface and let $g_i(t)$, $i = 1,2$, be two Ricci flows on $\Sigma$ defined for $t \in (0,T)$ such that 
    \begin{equation*}
        d_{g_i(t)} \to d \qquad \text{as } \; t \to 0
    \end{equation*}
    for $i = 1,2$ uniformly in $\Sigma \times \Sigma$. Suppose that 
    \begin{equation*}
        \limsup_{t \to 0} \int_\Sigma |\K_{g_i(t)}| \, d\mu_{g_i(t)} < \infty 
    \end{equation*}
    for $i = 1,2$. Then, $g_1(t) = g_2(t)$ for all $t \in (0,T)$.
\end{thm}
In \cite{Richardcanonical}, Richard established uniqueness of Ricci flow starting from a compact Alexandrov surface with curvature bounded below, in the class of Ricci flows with a uniform curvature lower bound. In this regard, Theorem \ref{UniquenessTheorem} is a very natural generalization, even in the case where the initial surface has curvature bounded below or it is even smooth.

Alternative to our proof, the existence result Theorem \ref{MainTheorem} also follows from very recent work of Deruelle--Guedj--Guenancia--Zeriahi \cite{DeruelleGuedjZeriahi} on Kähler--Ricci flow starting from (1,1)-currents on metric spaces. See also \cite{Guedj-Zeriahi17,DiNezza-Lu} for related results. While their work applies in a broader higher dimensional setting, our proof is more succinct and purely Riemannian; in contrast to \cite{DeruelleGuedjZeriahi}, we also address the uniqueness problem. While the uniqueness Theorem \ref{UniquenessTheorem} does not require a no-cusp assumption, it still remains an open question whether the existence Theorem \ref{MainTheorem} can be generalized to Reshetnyak surfaces with cusps.

\subsection*{Proof strategy and outline}
In Section \ref{sub:Reshetnyak}, we recall the precise definition of Reshetnyak surfaces and review some fundamental properties. We also recall an important technical result due to Chen--Li \cite{ChenLi}, generalizing foundational work of Reshetnyak \cite{Resh60I_ORI,Resh60II_ORI}, that yields convergence of distances provided that the total variation and positive part of the curvature measure converge. The absence of cusps is a key hypothesis here.

Section \ref{sec2} is devoted to the proof of Theorem \ref{MainTheorem}. Given a compact Reshetnyak surface $(\Sigma, e^{2u}g)$, we first construct a smooth approximating sequence that serves as initial data for Ricci flow, and combine it with the work of Topping--Yin \cite{TY24} to extract a Ricci flow $g(t) = e^{2u(t)}g$ such that $e^{2u(t)}$ converges to $e^{2u}$ in $L^1$ as $t \to 0$. Our approximating sequence is carefully constructed so that, in combination with the monotonicity of the $L^1$ norm of the curvature along Ricci flow, we have $|\KK_{g(t)}|(\Sigma) \to |\KK|(\Sigma)$ as $t \to 0$. Leveraging the uniform bound on $|\KK_{g(t)}|(\Sigma)$, we establish $L^p$ convergence $u(t) \to u$ and weak convergence of the curvature measure. From here, we obtain convergence of the total variation of the curvature measure, which is central in order to rule out cancellations of the positive and negative parts of $\KK_{g(t)}$ in the limit and deduce $\KK^+_{g(t)}\rightharpoonup\KK^+$. At this point, we can appeal to the aforementioned result of Chen--Li to establish distance convergence.

Finally, in Section \ref{sec: uniqueness proof} we give a short proof of the uniqueness Theorem \ref{UniquenessTheorem} and in Section \ref{sec:examples} we discuss several examples of Reshetnyak surfaces with and without cusps.

\subsubsection*{Acknowledgements}
During the preparation of this work, M. Flaim was funded by the Deutsche Forschungsgemeinschaft (DFG, German Research Foundation) under
Germany’s Excellence Strategy – EXC-2047/1 – 390685813 and later by the
Swiss National Science Foundation, Grant Nr. 200020 228012. A. Royo Abrego is funded by ANR project OrbiScaR (Orbifolds, courbure scalaire et rigidité) ANR-24-CE40-0702.

\subsubsection*{Declaration of AI use} AI tools were used by the authors only to proofread the arguments. The ideas and full proofs were developed by the authors, and the document does not contain any AI generated text.

\section{Reshetnyak surfaces}
\label{sub:Reshetnyak}
Between the 1950s and 1960s, Reshetnyak \cite{Resh54_ORI,Resh60I_ORI,Resh60II_ORI} introduced a powerful analytic approach to the theory of singular surfaces initiated by Alexandrov \cite{Alexandrov1948Curves, alexandrov1948intrinsic, Alexandrov1949DC} and Alexandrov--Zalgaller \cite{AlexandrovZalgaller65}; see also Reshetnyak's survey \cite{ReshSurvey_ORI}, Troyanov's introductory text \cite{Troyanov2006_ORI}. We refer the reader to the book of Fillastre--Slutskiy \cite{BookReshTheory} for English translations of Reshetnyak's original papers, an extensive introduction by Fillastre, and historical insights.

Let $(\Sigma,g)$ be an orientable compact Riemannian surface and denote by $\mu_g$ the induced Riemannian measure. Given $u \in L^1(\Sigma,g)$, a signed Radon measure $\omega$ on $\Sigma$ is said to be the \textit{weak Laplacian} of $u$ if
\begin{equation*}
    \int_\Sigma u \, \Delta_g \varphi \, d\mu_g = \int_\Sigma \varphi \, d\omega
\end{equation*}
holds for all $\varphi \in C^\infty(\Sigma)$. If $u \in C^2(\Sigma)$, integration by parts gives $d\omega = \Delta_g u \, d\mu_g$, which is a conformally invariant measure. Indeed, in any isothermal coordinate chart $(\Omega, \mathbf{x}_i)$, where the metric is conformally Euclidean, we have
\begin{align*}
    \int_\Omega \Delta\varphi(\mathbf{x}) \, u(\mathbf{x}) \, d\mathbf{x} = \int_\Omega \Delta_g\varphi(\mathbf{x}) \, u(\mathbf{x}) \, d\mu_g(\mathbf{x}) = \int_\Omega \varphi(\mathbf{x}) \, d\omega(\mathbf{x}) 
\end{align*}
for all $\varphi \in C^\infty_c(\Omega)$ and consequently 
\begin{equation}
    \label{eq: local rep formula}
    u(\mathbf{x}) = \frac{1}{2\pi} \int_\Omega \log|\mathbf{x} - \mathbf{y}| d\omega(\mathbf{y}) + H(\mathbf{x})
\end{equation}
for some harmonic function $H$ in $\Omega$, see \cite[Lemma 2.15]{Troyanov} for example\footnote{We are using the convention $\Delta_g = \Div_g \nabla$, whence the different sign from \cite{Troyanov}.}. Globally, $u$ may be written in terms of its weak Laplacian $\omega$ via the representation formula
\begin{equation*}
    u(x) = \int_\Sigma G(x,y) d\omega(y) + \frac{1}{\text{Area}(\Sigma,g)} \int_\Sigma u(y) \, d\mu_g(y) \,,
\end{equation*}
where $G(x,\cdot)$ is the Green kernel of $(\Sigma,g)$ with pole $x$, see \cite[Theorem 2.16]{Troyanov} or \cite[Theorem 4.13]{AubinBook}. We denote by $\mathcal V(\Sigma,g)$ the space of functions in $L^1(\Sigma,g)$ that admit a weak Laplacian. It follows easily from the local representation formula \eqref{eq: local rep formula} that $\mathcal V(\Sigma,g) \subset W^{1,q}(\Sigma,g)$ for all $1 \leq q < 2$. 

An important observation is that despite the conformal metric $e^{2u}g$ not being necessarily smooth, it has a well-defined curvature measure. To see this, let $\KK_g = \K_{g} \mu_g$ denote the curvature measure of the smooth metric $g$ and suppose that $u \in C^2(\Sigma)$. Then it follows from the formulas
\begin{equation*}
    \label{eq: scalar curv conf}
    \K_{e^{2u}g} = e^{-2u}\bigl(\K_{g} - \Delta_{g}u \bigr) \,, \qquad \mu_{e^{2u}g} = e^{2u} \mu_g
\end{equation*} 
that the curvature measures of conformally equivalent metrics satisfy
\begin{equation}
    \label{eq: curv measures conf identity}
    \KK_{e^{2u}g} = \KK_{g} - \Delta_gu \, \mu_g \,.
\end{equation}
Consequently, for general $u \in \mathcal V(\Sigma, g)$ with weak Laplacian $\omega$, we simply define
\begin{equation*}
    \KK = \KK_{g} - \omega
\end{equation*}
to be the curvature measure of $e^{2u}g$. We remark that $\KK$ is invariant under rescalings of $g$, or equivalently translations of $u$, and that $\KK(\Sigma) = 2\pi \chi(\Sigma)$ due to Gauss--Bonnet. The curvature measure may have atoms and indeed
\begin{equation*}
    \KK(\{x\}) = 2\pi - \text{ the sum of the angles of all triangles incident with the vertex } x.
\end{equation*}
In particular, $\KK(\{x\}) = 2\pi$ corresponds to points of zero cone angle, also known as \textit{cusps}.

\vspace{0.5cm}
\begin{figure}[!h]
    \centering
    \includegraphics[width=0.38\linewidth]{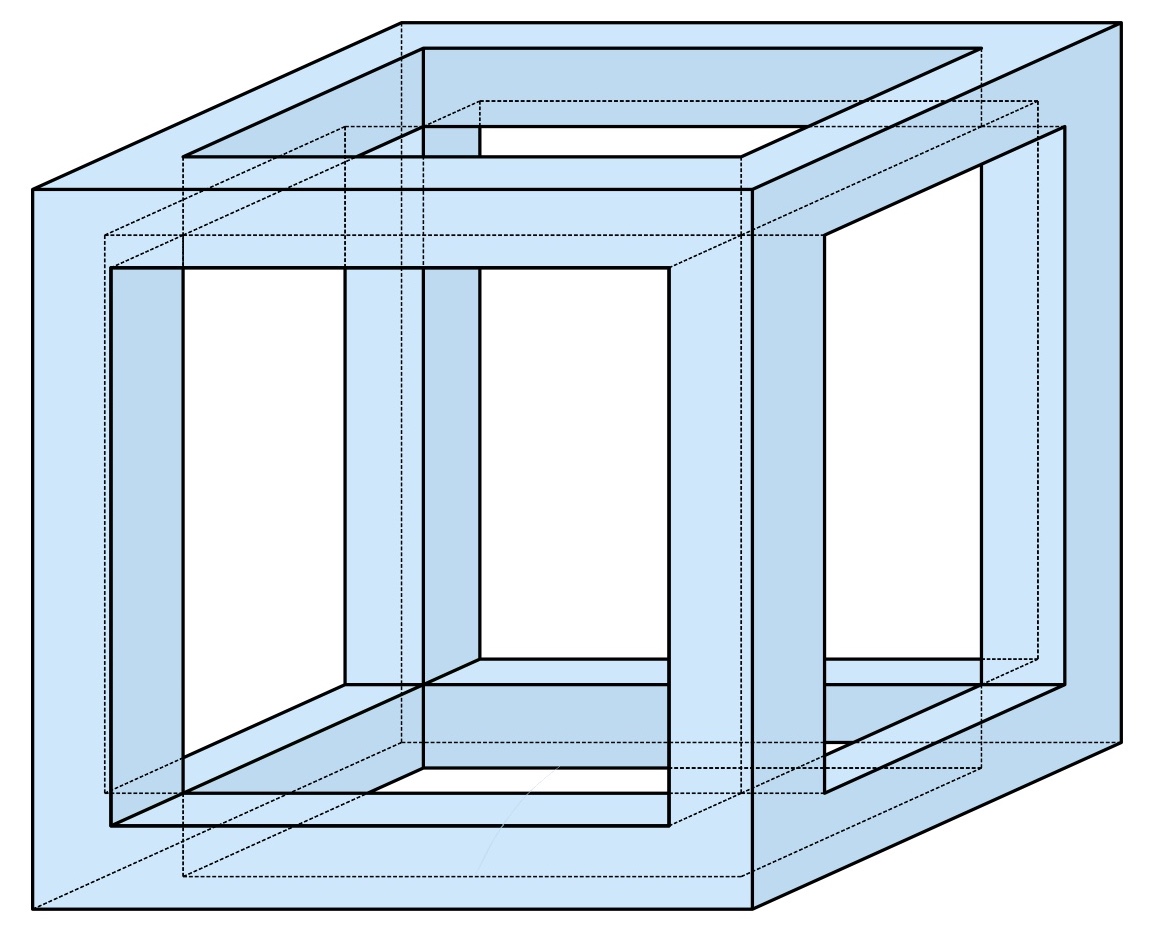}
    \caption{Example of a Reshetnyak surface of genus 5 with curvature measure $\KK$ consisting of 40 atoms located at the vertices: 8 vertices with $\KK(\{p_i\}) = \tfrac{\pi}{2}$, 24 vertices with $\KK(\{q_i\}) = -\tfrac{\pi}{2}$ and 8 vertices with $\KK(\{r_i\}) = -\pi$. We can check that $\KK(\Sigma) = 8 \left(\tfrac{\pi}{2}\right) + 24 \left(-\tfrac{\pi}{2}\right) + 8(-\pi) = -16 \pi$, as expected from Gauss--Bonnet.}
    \label{fig1}
\end{figure}
\vspace{0.5cm}

In this paper, we will always consider surfaces without cusps. The following lemma brings together several well-known results originally due to Reshetnyak \cite{Resh60II_ORI}, and revisited by several authors, see \cite[Corollary 4.3]{Troyanov1991_ORI} or \cite[Corollary 2.5]{ChenLi} for example.
\begin{lem}
    \label{lemma: no cusp finite a d}
    If $\KK(\{x\}) < 2\pi$ for all points $x \in \Sigma$, then $e^{u} \in W^{1,1}(\Sigma,g)$. In particular, the area measure
    \begin{equation}
        \label{eq: def area measure}
        \A = e^{2u} \mu_g
    \end{equation}
    and distance\footnote{The infimum is taken over all piecewise smooth curves from $x$ to $y$. Moreover, as $e^u$ here is chosen a suitable $L^1(\Sigma,g)$ representative, whose value along $\gamma$ coincide with the image of the trace operator. Alternatively, one can regard $u$ as difference of two subharmonic functions, which is well defined outside a polar set of zero Hausdorff dimension, \cite[Section 4.3.3]{fillastre_Intro}.}
    \begin{equation}
        \label{eq: Reshetnyak metric}
        d(x,y) = \inf_{\gamma}\left\{\int_0^1 e^{u(\gamma(s))} |\dot\gamma(s)|_{g(\gamma(s))} \, ds \right\}
    \end{equation}
    induced by the metric $e^{2u}g$ are finite.
\end{lem}
\begin{proof}
    By Jordan's decomposition theorem, the weak Laplacian of $u$ can uniquely be written like $\omega = \omega^+ - \omega^-$ for non-negative measures $\omega^+$ and $\omega^-$. By hypothesis, $\omega^-(\{x\}) =\KK^+(\{x\}) < 2\pi$ for every $x \in \Sigma$. In fact, it follows from continuity from above of measures that $\omega^-(\Omega) < 2\pi$ for sufficiently small domains $\Omega \subset\subset \Sigma$. After making $\Omega$ smaller if necessary, we may assume that there exist isothermal coordinates $\{\mathbf{x}_1, \mathbf{x}_2\}$ in $\Omega$ and therefore\footnote{Here we abuse notation and identify $\Omega$ with its image under the isothermal coordinates.}
    \begin{align*}
        u(\mathbf x) &= \frac{1}{2\pi}\int_\Omega \log|\mathbf{x} - \mathbf{y}| d\omega(\mathbf{y}) + H(\mathbf{x})
        \\
        &= \frac{1}{2\pi}\int_\Omega \log|\mathbf{x} - \mathbf{y}| d\omega^+(\mathbf{y}) - \frac{1}{2\pi}\int_\Omega \log|\mathbf{x} - \mathbf{y}| d\omega^-(\mathbf{y}) + H(\mathbf{x})
    \end{align*}
    for some harmonic function $H$ in $\Omega$, thanks to \eqref{eq: local rep formula}. Since $\Omega \subset \mathbb R^2$ is bounded, observe that
    \begin{equation*}
        \sup_{\mathbf{x},\mathbf{y} \in \Omega} \log|\mathbf{x} - \mathbf{y}| < \infty
    \end{equation*}
    and thereby
    \begin{align*}
        u(\mathbf x) &\leq C - \frac{1}{2\pi}\int_\Omega \log|\mathbf{x} - \mathbf{y}| d\omega^-(\mathbf{y}) = C + \fint_\Omega \log|\mathbf{x} - \mathbf{y}|^{-\frac{m}{2\pi}} d\omega^-(\mathbf{y})\,,
    \end{align*}
    assuming that $m \coloneq \omega^-(\Omega) > 0$. Using the monotonicity and convexity of the exponential function, we estimate via Jensen's inequality
    \begin{align*}
        e^{p u(\mathbf{x})} &\leq \frac{C}{m} \int_\Omega|\mathbf{x} - \mathbf{y}|^{-\frac{pm}{2\pi}} d\omega^-(\mathbf{y})
    \end{align*}
    and establish upon integration that
    \begin{align*}
        \int_\Omega e^{p u(\mathbf{x})} d\mathbf{x} &\leq \frac{C}{m} \int_\Omega\int_\Omega|\mathbf{x} - \mathbf{y}|^{-\frac{pm}{2\pi}} d\omega^-(\mathbf{y}) \, d\mathbf{x}
        \\
        &= \frac{C}{m} \int_\Omega\int_\Omega|\mathbf{x} - \mathbf{y}|^{-\frac{pm}{2\pi}} d\mathbf{x} \, d\omega^-(\mathbf{y}) < \infty
    \end{align*}
    if and only if $pm < 4\pi$. In particular $e^{u} \in L^{2+\delta}(\Omega)$ for some small $\delta > 0$ by hypothesis. Using that $u \in W^{1,q}(\Sigma,g)$ for all $1 \leq q < 2$, we get
    \begin{equation*}
        \int_\Omega|\nabla e^u| \, d\mathbf{x} = \int_\Omega e^u |\nabla u| \, d\mathbf{x} \leq \left(\int_\Omega e^{(2+\delta)u} \, d\mathbf{x}\right)^{\frac{1}{2+\delta}} \left(\int_\Omega |\nabla u|^{\frac{2+\delta}{1+\delta}} \, d\mathbf{x}\right)^{\frac{1+\delta}{2+\delta}} < \infty \,,
    \end{equation*}
    as $\frac{2+\delta}{1+\delta} < 2$, and thus $e^u \in W^{1,1}(\Omega)$. If $m = 0$ instead, then $e^u$ is bounded and the same argument works.
    
    Covering $\Sigma$ by such isothermal charts and using the local equivalence between $g$ and and the Euclidean metric, we deduce that $e^u \in W^{1,1}(\Sigma,g)$. In particular, $e^{2u} \in L^1(\Sigma,g)$ and the area measure \eqref{eq: def area measure} is finite. On the other hand, the trace embedding $W^{1,1}(U) \hookrightarrow L^1(\partial U)$ for any piecewise smooth domain $U \subset \Sigma$ yields that $e^u$ is integrable along Lipschitz curves, showing finiteness of the distance \eqref{eq: Reshetnyak metric}.
\end{proof}
We highlight that Lemma \ref{lemma: no cusp finite a d} is actually sharp in the sense that points with $\KK(\{x\}) > 2\pi$ are at infinite distance from any other point, see \cite[Theorem I]{Reshetnyak_isotermalI_fillastre}; as observed in Example \ref{ex: cusps}, cusps can be either at finite or infinite distance from other points. The intrinsic distance \eqref{eq: Reshetnyak metric} always satisfies the triangle inequality and $d(x,y) > 0$ for all $x \neq y$, see \cite[Theorem 4.1]{Resh60II_ORI}.  Moreover, the 2-dimensinoal Hausdorff measure induced by \eqref{eq: Reshetnyak metric} agrees with the area measure \eqref{eq: def area measure}, see \cite[Theorem 4.175]{fillastre_Intro}.
\begin{defn}
    A distance $d$ on an oriented surface $\Sigma$ is called \emph{subharmonic} or \emph{Reshetnyak} if it is given by \eqref{eq: Reshetnyak metric} for some smooth Riemannian metric $g$ and $u \in \mathcal V(\Sigma,g)$. In this case, we say that $(\Sigma, d)$ is a \emph{Reshetnyak surface} conformally represented by the metric $e^{2u}g$.
\end{defn}
A Reshetnyak distance is associated to a unique conformal class in $\Sigma$ in the sense that if $\Phi : (\Sigma,d_1) \to (\Sigma, d_2)$ is an isometry between two Reshetnyak surfaces conformally represented by $e^{2u_1}g_1$ and $e^{2u_2}g_2$ respectively, then $\Phi : (\Sigma,g_1) \to (\Sigma, g_2)$ is a conformal map, see \cite[Theorem 2.26]{Troyanov} and references therein. Moreover, if $e^{2u_1}g$ and $e^{2u_2}g$ induce the same Reshetnyak distance, then $u_1 \equiv u_2$. In other words, once we fix a smooth metric in the unique conformal class associated to a Reshetnyak surface, its conformal representation is unique. Throughout the paper we will often simply call $(\Sigma, e^{2u}g)$ a Reshetnyak surface.

Reshetnyak distances arise as uniform limits of distances induced by smooth Riemannian metrics with uniformly bounded integral curvature; in this case, the curvature measure is given by the weak limit of the smooth curvature measures of the approximating sequence. In the opposite direction, every Reshetnyak distance can be approximated by a sequence of smooth Riemannian metrics with a uniform bound on the integral curvature. Hence, the space of Reshetnyak surfaces can be seen as the closure of Riemannian surfaces with uniformly bounded integral curvature with respect to uniform distance convergence, see \cite[Section 2.1 \& Theorem 2.23]{Troyanov} and references therein. See also \cite{Debin,shioya} for related work. 

A striking property of Reshetnyak surfaces is that they can be characterized from a purely metric point of view. Given a smooth surface $\Sigma$ endowed with an intrinsic distance $d$ inducing the manifold topology, one can define a notion of curvature measure $\KK$ via the angle excess of small triangles and define \emph{Alexandrov surfaces with bounded integral curvature}, see \cite{AlexandrovZalgaller65} or \cite{ReshSurvey_ORI}. These surfaces generalize Alexandrov surfaces with curvature bounded below (CBB) or above (CBA) and in fact $(\Sigma, d)$ has CBB (respectively CBA) by $k \in \mathbb{R}$ if and only if $\KK \geq k \A$ (resp. $\KK \leq k \A$) as measures, see \cite{Reshetnyak93, AmbrosioBertrand16, marot2025} for details. A local version of the equivalence between Reshetnyak surfaces and Alexandrov surfaces with bounded integral curvature was established in \cite[Theorem III]{Resh60I_ORI} by Reshetnyak, and a global version is due to Huber \cite{Huber_ORI}.

The key observation of Reshetnyak is that, in the absence of cusps, weak convergence of the positive and absolute part of the curvature measure implies distance convergence. A global version of such convergence theorem, which will be important for our work, was recently proven by Chen--Li:
\begin{thm}[\protect{\cite[Theorem 4.13]{ChenLi}}]
    \label{thm: ChenLi 4.13}
    Let $(\Sigma,g)$ be a compact Riemannian surface and suppose that $(u_k)_k$ is a sequence of smooth functions on $\Sigma$ such that $g_k = e^{2u_k} g$ satisfy
    \begin{enumerate}
        \item[$(i)$] $\diam(\Sigma,g_k) = 1$,
        
        \item[$(ii)$] $\left|\KK_{g_k}\right| \rightharpoonup \nu$ and $\KK_{g_k}^+ \rightharpoonup \nu'$ for some Radon measures $\nu$ and $\nu'$ satisfying $\nu'(\{x\})< 2\pi$ for all $x \in \Sigma$.
    \end{enumerate}
    Then, there exists some function $u \in \mathcal V(\Sigma,g)$ such that $u_k \rightharpoonup u$ in $W^{1,q}(\Sigma,g)$ and $d_{g_k} \to d$ uniformly in $\Sigma\times \Sigma$, where $d$ is the Reshetnyak metric conformally represented by $e^{2u}g$.
\end{thm}

\section{Proof of Theorem \ref{MainTheorem}}
\label{sec2}
Let $(\Sigma,d)$ be a compact Reshetnyak surface conformally represented by a smooth Riemannian metric $g$ on $\Sigma$ and a function $u \in \mathcal V(\Sigma,g)$. We denote by $\omega$ the weak Laplacian of $u$ and by $\A$ and $\KK$ its area and curvature measures. Recall that $\KK(\{x\}) < 2\pi$ for all $x \in \Sigma$ by hypothesis, and consequently $\A(\Sigma) < \infty$ due to Lemma \ref{lemma: no cusp finite a d}.

We begin by constructing a suitable approximation of $(\Sigma,e^{2u}g)$. Instead of locally mollifying like in \cite[Proposition 2.10]{ChenLi}, we construct the approximation by exploiting the heat flow of $(\Sigma,g)$, avoiding technicalities related to patching charts via a partition of unity.

\begin{prop}
    \label{prop:approx sequence}
    There exists a sequence of smooth functions $(u_k)_k$ on $\Sigma$ such that $g_k = e^{2u_k}g$ satisfy
    \begin{equation}
        \label{eq: eq: area measure k converge}
        \lim_{k \to \infty} \int_\Sigma|
        e^{2u_k} - e^{2u}| \, d\mu_g = 0 
    \end{equation}
    \begin{equation}
        \label{eq: curv measure k converge}
        \lim_{k \to \infty}
        \int_\Sigma |\K_{g_k}| \ d\mu_{g_k} = |\KK|(\Sigma) \,,
    \end{equation}
\end{prop}
\begin{proof}
    Let $P_t$ be the heat semi-group of $(\Sigma,g)$. For any $f \in L^1(\Sigma,g)$, it is explicitly given by
    \begin{equation*}
        P_tf(x) = \int_\Sigma H_t(x,y) f(y) d\mu_g(y) \,,
    \end{equation*}
    where $H_t(x,y)$ is the heat Kernel of $(\Sigma,g)$. Since $u \in W^{1,q}(\Sigma,g)$, it follows from standard properties of the heat semi-group 
    that $u_k = P_{1/k}u \to u$ in $W^{1,q}(\Sigma,g)$ as $k \to \infty$. In particular, $e^{2u_k} \to e^{2u}$ a.e. up to a subsequence. Since the exponential function is convex, there holds by Jensen's inequality that
    \begin{equation*}
        e^{2u_k} = e^{2 P_{1/k}u} \leq P_{1/k}e^{2u} \,.
    \end{equation*}
    Due to $\A(\Sigma) < \infty$, we have that $e^{2u} \in L^1(\Sigma,g)$ and it follows again from standard properties of the heat semi-group that $P_{1/k}e^{2u} \to e^{2u}$ in $L^1(\Sigma,g)$ as $k \to \infty$. In particular, the sequence $(P_{1/k}e^{2u})_k$ is uniformly integrable, and so is $(e^{2u_k})_k$. It follows by Vitali's convergence theorem that $e^{2u_k}\to e^{2u}$ in $L^1(\Sigma,g)$, as desired.
    
    Next recall that the heat semi-group applied to a Radon measure $\mu$ gives a smooth function
    \begin{equation*}
        P_t\mu(x) = \int_\Sigma H_t(x,y) d\mu(y) \,.
    \end{equation*}
    Since $P_t$ commutes with its generator $\Delta_g$, we have
    \begin{equation*}
        \KK_{g_k} = \KK_g - \Delta_g (P_{1/k} u) \, \mu_g = \KK_g - (P_{1/k} \omega) \mu_g \,,
    \end{equation*}
    and it follows from standard properties of the heat semi-group that $(P_{1/k} \omega) \mu_g \rightharpoonup \omega$ as measures. Consequently, $\KK_{g_k} \rightharpoonup \KK$ as $k \to \infty$. In particular, by lower semi-continuity of total variation under weak convergence of measures (on the Banach space $(\mathcal M(\Sigma), \norm{\cdot}_{TV})$, this is the weak-* convergence)
    \begin{align}
        \label{eq:lscKK}
        |\KK|(\Sigma)\leq \liminf_{k\to \infty}|\KK_{g_k}|(\Sigma) \,.
    \end{align}
    On the other hand,
    \begin{align}
        \label{eq:totalvar1}
        |\KK_{g_k}|(\Sigma) &= \int_\Sigma \bigl|\K_g - P_{1/k}\omega \bigr| \, d\mu_g
        \\
        &\leq \int_\Sigma |\K_g - P_{1/k} \K_g| d\mu_g + \int_\Sigma |P_{1/k}(\K_g - \omega)| d\mu_g \,.
    \end{align}
    The first term vanishes in the limit while the second term satisfies, by Jensen's inequality,
    \begin{align}
        \int_\Sigma |P_{1/k}(\K_g d\mu_g - \omega)|d\mu_g &\leq \int_\Sigma P_{1/k} |\K_g d\mu_g - \omega | d\mu_g \to \int_\Sigma |\K_g d\mu_g - \omega| d\mu_g = |\KK|(\Sigma) \,.
    \end{align}
    We conclude that $|\KK_{g_k}|(\Sigma) \to |\KK|(\Sigma)$ as $k \to \infty$.
\end{proof}

With the smooth approximation $g_k = e^{2u_k}g$ of Proposition \ref{prop:approx sequence} at hand, we consider the unique smooth complete Ricci flows $g_k(t) = e^{2u_k(t)}g$ defined for $t \in [0,T_k)$ with 
\begin{equation*}
    T_k = 
    \begin{dcases}
        +\infty \quad &\text{if } \; \chi(\Sigma) \leq 0
        \\
        \frac{\text{Area}(\Sigma,g_k)}{8\pi} &\text{if } \; \chi(\Sigma) > 0
    \end{dcases}
\end{equation*}
attaining the initial datum $g_k$, see \cite{Hamilton88,Chow91}. Observe that $e^{2u_k} \mu_{g} \rightharpoonup \A$ as measures by \eqref{eq: eq: area measure k converge} and that $T_k \to T$ given in \eqref{eq: max time T} as $k \to \infty$. Appealing to the compactness result \cite[Lemma 4.2]{TY24} as well as \cite[Section 4.4, Proposition 4.6]{TY24}, we can extract a subsequence converging smoothly locally in $\Sigma \times (0,T)$ to a smooth complete Ricci flow $g(t) = e^{2u(t)}g$ satisfying 
\begin{equation}
    \label{eq: Topping-Yin convergence}
    \lim_{t \to 0} \|
    e^{2u(t)} - e^{2u}\|_{L^1(\Sigma,g)} = 0 \,.
\end{equation}

\subsection{\texorpdfstring{$L^p$}{Lp} convergence}
Next we show that $u(t)$ converges to $u$ in $L^p(\Sigma,g)$ for all $p < \infty$ as $t \to 0$. First, we need the following uniform bound.
\begin{lem}
    \label{lemma: int R(t) bounded}
    For each $t \in (0,T)$ there holds 
    \begin{equation*}
        \int_\Sigma |\K_{g(t)}| \, d\mu_{g(t)} \leq |\KK|(\Sigma) \,.
    \end{equation*}
\end{lem}
\begin{proof}
    Using the well-known evolution equations
    \begin{equation*}
        \frac{\partial}{\partial t}\K_{g(t)} = \Delta_{g(t)} \K_{g(t)} + 2\K_{g(t)}^2 \qquad \text{and} \qquad \frac{\partial}{\partial t} d\mu_{g(t)} = -2\K_{g(t)} d\mu_{g(t)}
    \end{equation*}
    along Ricci flow, we compute
    \begin{align*}
        \frac{d}{dt}\int_\Sigma |\K_{g(t)}| d\mu_{g(t)} &= \int_\Sigma \partial_t|\K_{g(t)}| d\mu_{g(t)} + \int_\Sigma |\K_{g(t)}| \partial_t d\mu_{g(t)} 
        \\
        &= \int_\Sigma \sgn\bigl(\K_{g(t)}\bigr)\Bigl(\Delta_{g(t)} \K_{g(t)} + 2\K_{g(t)}^2\Bigr) d\mu_{g(t)} - 2\int_\Sigma |K_{g(t)}| \K_{g(t)} d\mu_{g(t)} 
        \\
        &= \int_\Sigma \sgn(\K_{g(t)})\Delta_{g(t)} \K_{g(t)} d\mu_{g(t)} \,.
    \end{align*}
    By the Kato inequality (to be understood in the weak sense) $\Delta_{g(t)}|\K_{g(t)}| \geq \sgn(\K_{g(t)})\Delta_{g(t)}\K_{g(t)}$ and compactness of $\Sigma$, we deduce that
    \begin{equation*}
        t \mapsto |\KK_{g(t)}|(\Sigma) 
    \end{equation*}
    is non-increasing along Ricci flow. Combining with the property \eqref{eq: curv measure k converge} in the construction of the Ricci flow $g(t)$, we conclude that
    \begin{align*}
        \int_\Sigma |\K_{g(t)}| \, d\mu_{g(t)} &= \lim_{k \to \infty} \int_\Sigma |\K_{g_k(t)}| \, d\mu_{g_k(t)} \leq \lim_{k \to \infty} \int_\Sigma |\K_{g_k}| \, d\mu_{g_k} = |\KK|(\Sigma)
    \end{align*}
    for any $t \in (0,T)$.
\end{proof}
The following argument is inspired by \cite[Proposition 2.19]{Troyanov}.
\begin{prop}
    \label{prop: Lp convergence}
    For every $p < \infty$, there holds
    \begin{equation*}
        \lim_{t \to 0} \|u(t) - u\|_{L^p(\Sigma,g)} = 0 \,.
    \end{equation*}
\end{prop}
\begin{proof}
    By the Green representation formula, we may write
    \begin{equation*}
        u(t,x) = \int_\Sigma G(x,y) \Delta_{g} \, u(t,y) \, d\mu_g(y) + \frac{1}{\text{Area}(\Sigma,g)} \int_\Sigma u(t,y) \, d\mu_g(y) \,,
    \end{equation*}
    where $G(x,\cdot)$ is the Green kernel of $(\Sigma,g)$ with pole $x$. Recall that there always exists a unique Green kernel on compact surfaces, it satisfies $G(x,y) = G(y,x)$, and it belongs to the Sobolev space\footnote{This follows easily from the estimates $|G(x,y)| \leq C(1+|\log d_g(x,y)|)$ and $|\nabla G(x,y)| \leq C d_g(x,y)^{-1}$, see \cite[Theorem 4.13]{AubinBook}.} $G(x, \cdot) \in W^{1,q}(\Sigma,g)$ for all $q < 2$ and $x \in \Sigma$. We define 
    \begin{equation}
        \label{eq: tilde u def}
        \tilde u(t,x) \coloneq u(t,x) - \frac{1}{\text{Area}(\Sigma,g)} \int_\Sigma u(t,y) \, d\mu_g(y)
    \end{equation}
    and estimate, for $q < 2$,
    \begin{align*}
        \|\tilde u(t)\|_{W^{1,q}(\Sigma,g)} &\leq \int_\Sigma \|G(\cdot,y)\|_{W^{1,q}(\Sigma,g)} |\Delta_{g} \, u(t,y)| \, d\mu_g(y) 
        \\
        &\leq \sup_{y \in \Sigma} \|G(\cdot,y)\|_{W^{1,q}(\Sigma,g)}\int_\Sigma |\Delta_{g} \, u(t)| \, d\mu_g
        \\
        &\leq \sup_{y \in \Sigma} \|G(\cdot,y)\|_{W^{1,q}(\Sigma,g)} \left(\int_\Sigma |\K_{g}| \, d\mu_g + \int_\Sigma |\K_{g(t)}| \, d\mu_{g(t)} \right) \,.
    \end{align*}
    In the last inequality we have used the formulas \eqref{eq: scalar curv conf}. In light of Lemma \ref{lemma: int R(t) bounded} and the compactness of $\Sigma$, we deduce that $\tilde u(t)$ is bounded in $W^{1,q}(\Sigma,g)$ uniformly in $t$. It follows from the Rellich--Kondrachov compactness theorem that there exists a sequence $t_j \to 0$ such that
    \begin{equation*}
        \tilde u(t_j) \to \tilde u \quad \text{in } \; L^{p}(\Sigma, g)
    \end{equation*}
    as $k \to \infty$ for every $p < \tfrac{2q}{2-q}$, and thus for every $p < \infty$. In particular, 
    \begin{equation}
        \label{eq: int tilde u 0}
        \int_\Sigma \tilde u(x) \, d\mu_g(x) = 0
    \end{equation}
    and $\tilde u(t_j) \to \tilde u$ point-wise almost everywhere in $\Sigma$. On the other hand, we know that $e^{2u(t)} \to e^{2u}$ in $L^1(\Sigma,g)$ as $t \to 0$ from \eqref{eq: Topping-Yin convergence} and thus $u(t) \to u$ almost everywhere in $\Sigma$ too, up to a subsequence. Consequently, in view of \eqref{eq: tilde u def},
    \begin{equation*}
         u(x) - \tilde u(x) = \frac{1}{\text{Area}(\Sigma,g)} \lim_{j \to \infty} \int_\Sigma u(t_j,y) \, d\mu_g(y)
    \end{equation*}
    for almost every $x \in \Sigma$. Note that the right-hand side is a constant independent of $x$. Integrating over $(\Sigma,g)$ and using \eqref{eq: int tilde u 0}, we deduce that
    \begin{equation*}
        \lim_{j \to \infty} \int_\Sigma u(t_j,y) \, d\mu_g(y) = \int_\Sigma u(x) \, d\mu_g(x)
    \end{equation*}
    and thereby
    \begin{align*}
        \lim_{j \to \infty}\|u(t_j) - u\|_{L^p(\Sigma,g)} &\leq \lim_{j \to \infty}\|\tilde u(t_j) - \tilde u\|_{L^p(\Sigma,g)} 
        \\
        &\quad + \text{Area}(\Sigma,g)^{\frac{1}{p}-1} \lim_{j \to \infty} \,\Biggl|\int_\Sigma u(t_j,y) d\mu_g - \int_\Sigma u(y) d\mu_g\Biggr| = 0 \,.
    \end{align*}
    In particular, we have shown that for any sequence of times $t_j \to 0$ such that $u(t_j)$ is convergent in $L^p(\Sigma,g)$, the limit must be $u$. It follows that $u(t) \to u$ in $L^p(\Sigma,g)$ as $t \to 0$.
\end{proof}

\subsection{Weak convergence of curvature measures}
In the next step, we show that the curvature measures of the limit Ricci flow $g(t)$, as well as its total variation, converge as $t \to 0$ to the curvature measure and the total variation of the initial Reshetnyak surface.
\begin{prop}
    \label{prop: curv meassure conv}
    As $t \to 0$, there holds the weak convergence of measures
    \begin{equation*}
        \KK_{g(t)} \rightharpoonup \KK \,.
    \end{equation*}
\end{prop}
\begin{proof}
    In view of the identity \eqref{eq: curv measures conf identity} we only need to show that $\Delta_{g}u(t) \, d\mu_g \rightharpoonup \omega$ as measures. Fix first $f \in C^2(\Sigma,g)$. Then, by definition of $\omega$,
    \begin{align*}
        \label{eq:conv_in_distribution}
        \left|\int_{\Sigma} f \Delta_{g}u(t) \, d\mu_g - \int_\Sigma f d\omega \right| &\leq \int_\Sigma |\Delta_gf| |u(t) - u| \, d\mu_g
        \\
        &\leq \sup_\Sigma |\Delta_gf| \int_\Sigma |u(t) - u| \, d\mu_g \ \to  \ 0
    \end{align*}
    due to Proposition \ref{prop: Lp convergence}. Now, if $f\in C^0(\Sigma)$, let $(f_k)_k$ be a sequence of functions in $C^2(\Sigma,g)$ such that $f_k\to f$ uniformly. Then
    \begin{align*}
        \left|\int_{\Sigma} f \Delta_{g}u(t) \, d\mu_g - \int_\Sigma f d\omega \right|&
        \\
        &\hspace{-2cm}\leq \left|\int_{\Sigma} (f - f_k) \Delta_{g}u(t) \, d\mu_g \right| + \left|\int_{\Sigma} f_k \Delta_{g}u(t) \, d\mu_g - \int_\Sigma f_k d\omega \right| + \left|\int_{\Sigma} (f_k - f) d\omega \right|  \\
        &\hspace{-2cm}\leq \sup_\Sigma|f - f_k| \left(\int_\Sigma|\Delta_gu(t)| \, d\mu_g + |\omega|(\Sigma) \right) + \left|\int_{\Sigma} f_k \Delta_{g}u(t) \, d\mu_g - \int_\Sigma f_k d\omega \right|
    \end{align*}
    The second term goes to zero when $k \to \infty$ as before, whilst for the first term we have the uniform bound
    \begin{align*}
        \limsup_{t \to 0} \int_\Sigma|\Delta_gu(t)| \, d\mu_g
        &\leq \limsup_{t \to 0} \left(\int_\Sigma |\K_{g}| \, d\mu_g + \int_\Sigma |\K_{g(t)}| \, d\mu_{g(t)} \right) < \infty
    \end{align*}
    given by Lemma \ref{lemma: int R(t) bounded}.
    Sending $t\to 0$ and then $k\to\infty$ we conclude.
\end{proof}

\begin{cor}
    \label{cor: total variation conv}
    As $t \to 0$, the following hold:
    \begin{enumerate}
        \item[$(i)$] $|\KK_{g(t)}|(\Sigma) \to |\KK|(\Sigma)$.
        
        \item[$(ii)$] $\KK_{g(t)}^\pm \rightharpoonup \KK^\pm$ as measures.
    \end{enumerate}
\end{cor}
\begin{proof}
    By Lemma \ref{lemma: int R(t) bounded}, we known that
    \begin{align}
        \limsup_{t\to 0}|\KK_{g(t)}|(\Sigma) \leq |\KK|(\Sigma) \,,
    \end{align}
    whereas combining Proposition \ref{prop: curv meassure conv} with the lower semi-continuity of the total variation under weak convergence of measures, we have
    \begin{align*}
        |\KK|(\Sigma)\leq \liminf_{t\to 0}|\KK_{g(t)}|(\Sigma) \,.
    \end{align*}
    The assertion $(i)$ follows. 
    
    Next, we use the compactness of $\Sigma$ and the uniform bound
    \begin{equation*}
        \limsup_{t \to 0}|\KK_{g(t)}^\pm|(\Sigma) \leq \limsup_{t \to 0} |\KK_{g(t)}|(\Sigma) < \infty
    \end{equation*}
    to appeal to Banach--Alaoglu and obtain a sequence $t_j \to 0$ and some positive Radon measures $\alpha$ and $\beta$ such that
    \begin{equation*}
        \KK_{g(t_j)}^+ \rightharpoonup \alpha \qquad \text{and} \qquad \KK_{g(t_j)}^- \rightharpoonup \beta
    \end{equation*}
    as $j \to \infty$. By the weak convergence of Proposition \ref{prop: curv meassure conv},
    \begin{equation*}
        \KK^+_{g(t_j)} - \KK^-_{g(t_j)} = \KK_{g(t_j)} \rightharpoonup \KK = \KK^+ - \KK^- \,,
    \end{equation*}
    and we deduce by uniqueness of weak limits that $\alpha - \beta = \KK^+ - \KK^-$. Hence $\alpha = \KK^+ + \lambda$ and $\beta = \KK^- + \lambda $ for the measure $\lambda= \alpha - \KK^+ = \beta - \KK^-$. Moreover, $\lambda$ is a nonnegative measure: since $\KK^+$ and $\KK^-$ are mutually singular, there is $P\subset \Sigma$ with $\KK^+(P)=\KK^+(\Sigma)$ and $\KK^-(P)=0$, and
    \begin{align*}
        \lambda(A) &= \lambda(A\cap P) + \lambda(A \cap P^c)
        \\
        &= (\beta-\KK^-)(A\cap P) + (\alpha -\KK^+)(A\cap P^c) = \beta(A\cap P) + \alpha(A\cap P^c) \geq 0 \,.
    \end{align*}
    But then
    \begin{align}
        |\KK_{g(t_j)}|(\Sigma) = \KK_{g(t_j)}^+(\Sigma) + \KK_{g(t_j)}^-(\Sigma) \to \alpha(\Sigma) + \beta(\Sigma)
    \end{align}
    as well as 
    \begin{align}
        |\KK_{g(t_j)}|(\Sigma) \to |\KK|(\Sigma) = \KK^+(\Sigma) + \KK^-(\Sigma) \,,
    \end{align}
    implying that
    \begin{align}
        \KK^+(\Sigma) + \KK^-(\Sigma) = \alpha(\Sigma) + \beta(\Sigma) = (\KK^+ + \lambda)(\Sigma) + (\KK^- + \lambda)(\Sigma) = \KK^+(\Sigma) + \KK^-(\Sigma) + 2\lambda(\Sigma) \,.
    \end{align}
    We conclude that $\lambda\equiv 0$ and consequently $\alpha = \KK^+$ and $\beta = \KK^-$. Since the same holds true for any convergent subsequence, we conclude that 
    \begin{equation*}
        \KK_{g(t)}^+ \rightharpoonup \KK^+ \qquad \text{and} \qquad \KK_{g(t)}^- \rightharpoonup \KK^-
    \end{equation*}
    as $t \to 0$, which finishes the proof.
\end{proof}

\subsection{Uniform convergence of distances}

Finally, we appeal to the careful blow-up analysis of Chen--Li \cite{ChenLi}, under the crucial assumption that $\KK(\{x\}) < 2\pi$ for all $x \in \Sigma$, and establish distance convergence along Ricci flow.
\begin{prop}
    As $t \to 0$, there holds
    \begin{equation*}
        \sup_{x,y \in \Sigma} \bigl|d_{g(t)}(x,y) - d(x,y)\bigr| \to 0
    \end{equation*}
\end{prop}
\begin{proof}
    In order to use Theorem \ref{thm: ChenLi 4.13}, we need a diameter control in order to fix the scale. For that purpose, we define $\tilde u(t) = u(t) - \alpha(t)$ and $\tilde g(t) = e^{2\tilde u(t)}g$, where
    \begin{equation*}
        \alpha(t) = \ln \bigl| \diam(\Sigma,g(t))\bigr| \,.
    \end{equation*}
    Then, $\diam(\Sigma,\tilde g(t)) = 1$ for all $t \in (0,T)$, whilst
    \begin{align*}
        \KK_{\tilde g(t)} = \KK_{\tilde g(t)} \rightharpoonup \KK \qquad \text{and} \qquad \KK^{+}_{\tilde g(t)} = \KK^{+}_{\tilde g(t)} \rightharpoonup \KK^{+}
    \end{align*}
    as $t \to 0$ due to the scaling invariance of the curvature measure, Proposition \ref{prop: curv meassure conv} and Corollary \ref{cor: total variation conv}. Moreover, $\KK^+(\{x\}) < 2\pi$ by assumption. It follows from Theorem \ref{thm: ChenLi 4.13} that there exists some $\tilde u \in \mathcal V(\Sigma,g)$ such that 
    \begin{align*}
        \tilde u(t) \rightharpoonup \tilde u \qquad &\text{in } \; W^{1,q}(\Sigma,g)
        \\
        d_{\tilde g(t)} \to d_{\tilde g} \qquad &\text{in } \; C^0(\Sigma \times \Sigma)
    \end{align*}
    as $t \to 0$ for any $q < 2$, where $\tilde g = e^{2\tilde u}g$. On the other hand, since $u(t) \to u$ in $L^1(\Sigma,g)$ by Proposition \ref{prop: Lp convergence}, we have that
    \begin{equation*}
        \lim_{t \to 0} \alpha(t) = \alpha = u - \tilde u \,.
    \end{equation*}
    Consequently, we may estimate
    \begin{align*}
        \sup_{x,y \in \Sigma}\bigl|d_{g(t)}(x,y) - d(x,y)\bigr| &= \sup_{x,y \in \Sigma}\bigl|d_{e^{2\tilde u(t) + 2\alpha}g}(x,y) - d_{e^{2\tilde u + 2\alpha}g}(x,y)\bigr|
        \\
        &= \sup_{x,y \in \Sigma}\bigl|e^{\alpha(t)} d_{e^{2\tilde u(t)}g}(x,y) - e^{\alpha}d_{e^{2\tilde u}g}(x,y)\bigr|
        \\
        &\leq \bigl|e^{\alpha(t)} - e^{\alpha}\bigr| \sup_{x,y \in \Sigma}d_{\tilde g(t)}(x,y) + e^\alpha \sup_{x,y \in \Sigma}\bigl|d_{\tilde g(t)}(x,y) - d_{\tilde g}(x,y)\bigr|
    \end{align*}
    and the assertion follows.
\end{proof}

\section{Proof of Theorem \ref{UniquenessTheorem}}
\label{sec: uniqueness proof}
Let $g_i(t)$, $i = 1,2$, be two Ricci flows on $(0,T)$ such that 
\begin{equation*}
    d_{g_i(t)} \to d \qquad \text{as } \; t \to 0
\end{equation*}
for $i = 1,2$ uniformly in $\Sigma \times \Sigma$. Since Ricci flow stays within the same conformal class, we may write $g_i(t) = e^{2u_i(t)}g_i$ for some fixed Riemannian metrics $g_i$. Since
\begin{equation}\label{eq:bdd_curvature_hp}
    \limsup_{t \to 0} \int_\Sigma |\K_{g_i(t)}| \, d\mu_{g_i(t)} < \infty
\end{equation}
by hypothesis, Banach--Alaoglu gives a sequence of times $t_\alpha \to 0$ such that
\begin{equation*}
    \KK_{g_i(t_\alpha)} \rightharpoonup \nu_i \qquad \text{and} \qquad \KK^+_{g_i(t_\alpha)} \rightharpoonup \nu'_i
\end{equation*}
as $\alpha \to \infty$ for some signed Radon measures $\nu_i$ and $\nu'_i$. By \cite[Theorem 3.14 (2)]{ChenLi}, we have that $u_i(t_\alpha) \to u_i$ in $W^{1,q}(\Sigma,g_i)$ for every $q < 2$ and that the Reshetnyak distance $d$ can be conformally represented both by $e^{2u_1}g_1$ and $e^{2u_2}g_2$. It follows that $g_1$ is conformal to $g_2$ and we may take without loss of generality $g \coloneq g_1 = g_2$ and $u \coloneq u_1 = u_2$. On the other hand, for any $0 < t_\beta < t_\alpha$, we get
\begin{align}
    \int_\Sigma \Bigl|e^{2u_i(t_\alpha)}-e^{2u_i(t_\beta)}\Bigr| \, d\mu_{g} &= \int_\Sigma \left| \int_{t_\beta}^{t_\alpha} \partial_t e^{2u_i(t)} dt\right|d\mu_{g} 
    \\
    &\leq \int_{t_\beta}^{t_\alpha} \int_\Sigma \Bigl|\partial_t e^{2u_i(t)}\Bigr| d\mu_{g}dt 
    \\
    &= \int_{t_\beta}^{t_\alpha} \int_\Sigma 2|\K_{g_i(t)}| d\mu_{g_i(t)}dt 
    \\
    &\leq C(t_\alpha - t_\beta)
\end{align} 
thanks to the hypothesis \eqref{eq:bdd_curvature_hp}, showing that the sequence $(e^{2u(t_\alpha)})_\alpha$ is Cauchy and thus convergent in $L^1(\Sigma,g)$. Since $u_i(t_\alpha) \to u$ in $W^{1,q}(\Sigma,g_i)$, it must be that $e^{2u_i(t_\alpha)}\to e^{2u}$ in $L^1(\Sigma,g)$.
At this point, it follows from Topping--Yin's uniqueness within a conformal class \cite[Theorem 1.4]{TY24} that $g_1(t) = g_2(t)$ for all $t \in (0,T)$.

\section{Examples}
\label{sec:examples}
In this final section we look at some well-known examples of Reshetnyak surfaces with unbounded curvature, that is, they are neither CBB nor CBA.

\begin{ex}[\textbf{Metrics with prescribed curvature measure}]
    \label{ex: prescribed}
    Let $(\Sigma,g)$ be a compact smooth Riemannian surface. Given a signed Radon measure $\mu$ satisfying $\mu(\Sigma) = 2\pi\chi(\Sigma)$, the function
    \begin{equation*}
        u(x) = \int_\Sigma G(x,y) \K_g(y)d\mu_g(y) - \int_\Sigma G(x,y) d\mu(y)
    \end{equation*}
    solves $\Delta_gu = \KK_g - \mu$ in the sense that $\KK_g - \mu$ is the weak Laplacian of $u$, see \cite[Proposition 2.17]{Troyanov}. Indeed, $u$ is unique up to constant functions. Therefore, the curvature measure of $e^{2u}g$ equals to $\mu$. This means that, up to scale, there is a unique Reshetnyak metric on $\Sigma$ with prescribed curvature measure $\mu$ as long as $\mu(\Sigma) = 2\pi\chi(\Sigma)$. When $\mu$ is not absolutely continuous with density bounded below (resp. above), the resulting space is not CBB (resp. CAT). In \cite{dima2020fractal}, for example, the authors studied such surfaces when $\mu$ is supported on a fractal set.
\end{ex}

\begin{ex}[\textbf{Doublings and gluings}] 
    \label{ex: doublings and gluings}
    Let $\Omega \subset \mathbb R^2$ be a connected, open, bounded set with smooth boundary and let $\hat\Omega$ be its \textit{doubling}, that is, the gluing of two copies of $\Omega$ along their common boundary $\partial\Omega$ through the identity map. It follows from the work of Burago--Gromov--Perelman \cite[13.3]{BGP92} that $\hat \Omega$ is $\mathrm{CBB}(0)$ if and only if $\Omega$ is convex, while it is not $\mathrm{CBB}(k)$ for any $k \in \mathbb{R}$ otherwise. On the other hand, the doubling $\hat{\Omega}$ is always a Reshetnyak surface with $\KK = 2\kappa \mathcal H^1 |_{\partial \Omega}$, where $\kappa$ is the geodesic curvature of $\partial \Omega$ (see \cite[Section 2.4]{Troyanov}). More generally, if $\Sigma_1$ and $\Sigma_2$ are smooth surfaces with isometric boundary $\partial \Sigma := \partial\Sigma_1 \cong \Sigma_2$, then the gluing them along their boundary produces a Reshetnyak surface with curvature measure $\KK = \KK_{\Sigma_1} + \KK_{\Sigma_2} +(\kappa_1+\kappa_2) \mathcal H^1 |_{\partial \Sigma}$, where $\kappa_i$ is the geodesic curvature of $\partial\Sigma_i$ in $\Sigma_i$. Note that in this case the space may be branching, see \cite{cmt24}.
\end{ex}

\begin{ex}[\textbf{Standard cusps}]
    \label{ex: cusps}
    The following examples were introduced by Hulin--Troyanov \cite[Section 2.2]{HulinTroyanov}. For any $\alpha > 0$, consider the rotationally symmetric Riemannian metric
    \begin{equation}
        g_\alpha = \frac{1}{r^2 |\log r|^{2\alpha}} \bigl(dr^2 + r^2 d\theta^2\bigr)
    \end{equation}
    on the unit disk $\mathbb D$. Note that $g_\alpha$ is conformal to the Euclidean metric with a conformal factor that is smooth away from the origin. Its area and curvature measures are given by
    \begin{equation*}
        \A = \frac{1}{r |\log r|^{2\alpha}} dr d\theta \qquad \text{and} \qquad  \KK = 2\pi\delta_0 - \frac{\alpha}{r |\log r|^{2}} dr d\theta \,.
    \end{equation*}
    First, notice that neighbourhoods around the origin have finite area if and only if $\alpha > \frac{1}{2}$. Second, the surface is negatively curved except at the origin, where there is a cusp with $\KK(\{0\}) = 2\pi$. In the $\alpha = 1$ case, we have $\KK = 2\pi \delta_0 - \A$ and the surface has curvature equal to $-1$ everywhere away from the origin; this is the well known \textit{hyperbolic cusp} or \textit{pseudosphere}. We may use the radial coordinate $s = -\log r$ in order to write the metric as
    \begin{equation*}
        g_\alpha = s^{-2\alpha} \bigl(ds^2 + d\theta^2\bigr) 
    \end{equation*}
    where $s \in (0,\infty)$ with $s=\infty$ corresponding to the origin of the disk. 
    \begin{figure}[h!]
    \centering
    \begin{minipage}[b]{0.32\textwidth}
        \centering
        \includegraphics[width=\linewidth,height=6cm,keepaspectratio]{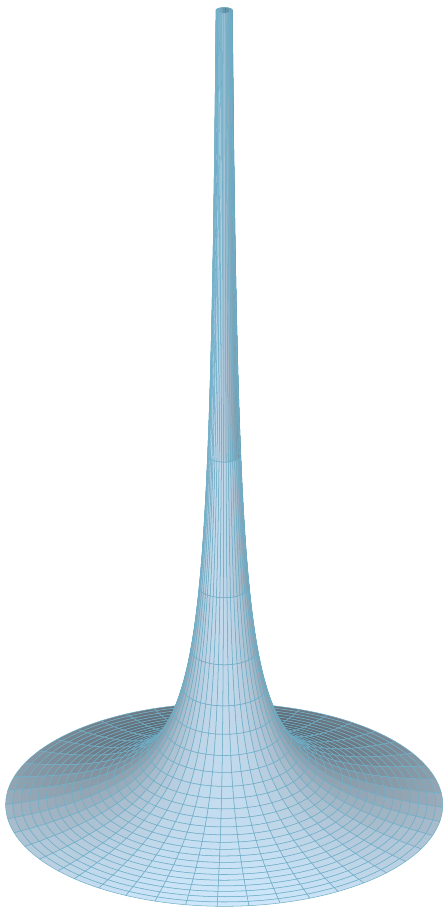}
    \end{minipage}
    \hspace{.005\textwidth}
    \begin{minipage}[b]{0.32\textwidth}
        \centering
        \includegraphics[width=\linewidth,height=6cm,keepaspectratio]{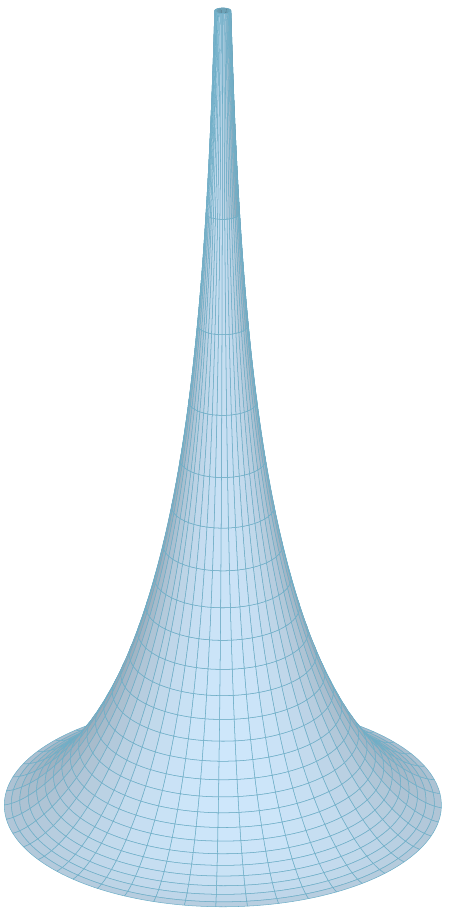}
    \end{minipage}
    \hspace{.005\textwidth}
    \begin{minipage}[b]{0.32\textwidth}
        \centering
        \includegraphics[width=\linewidth,height=6cm,keepaspectratio]{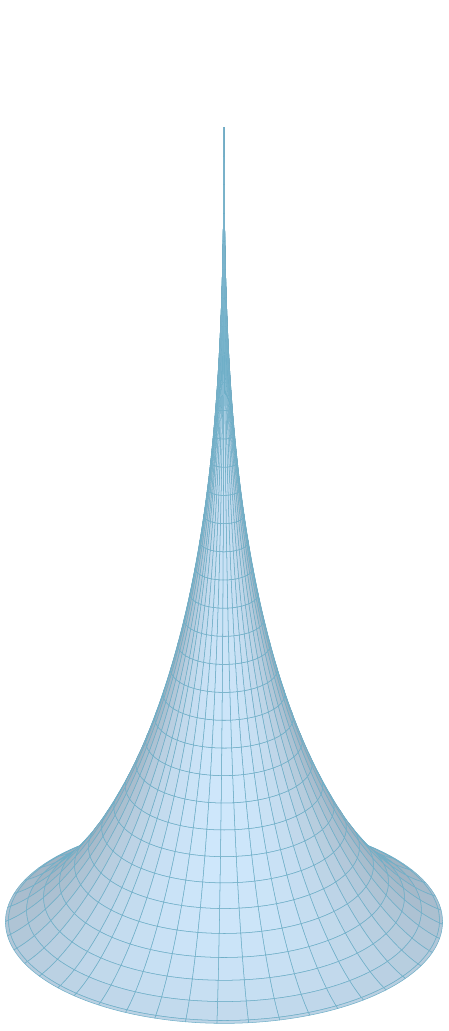}
    \end{minipage}

    \caption{The cusp metric $g_\alpha$ embedded in $\mathbb R^3$ as surface of revolution for values $\alpha = \tfrac{1}{2}$, $\alpha = 1$ and $\alpha = \tfrac{3}{2}$, from left to right. In the cases $\alpha = \tfrac{1}{2}$ and $\alpha = 1$, the interior radius is truncated for visualization purposes.}
    \label{fig:cusps}
    \end{figure}

    \noindent
    Note that the metric is cylindrical for $\alpha = 0$, and that the length of a radial curve $\gamma$ approaching the origin is
    \begin{equation*}
        L[\gamma] = \int_{s_0}^\infty\sqrt{g_\alpha(\dot\gamma(s),\dot\gamma(s))} ds = \int_{s_0}^\infty s^{-\alpha} ds \,.
    \end{equation*}
    Hence, the cusp at the origin is at finite distance if and only if $\alpha > 1$. We may realize $g_\alpha$ as the induced metric of a surface of revolution, that is, a rotationally symmetric hypersurface of $\mathbb R^3$ parameterized by
    \begin{equation*}
        F(s,\theta) = \Bigl(\rho(s) \cos\theta, \rho(s)\sin\theta, z(s)\Bigr) \,.
    \end{equation*}
    A routine computation shows that the induced metric of a surface of revolution is then given by
    \begin{equation*}
        g = \bigl(\dot\rho(s)^2 + \dot z(s)^2\bigr) ds^2 + \rho^2(s) d\theta^2 \,,
    \end{equation*}
    and comparing with our metric $g_\alpha$, we see that
    \begin{equation*}
        \rho(s) = s^{-\alpha} \qquad \text{and} \qquad \dot\rho(s)^2 + \dot z(s)^2 = s^{-2\alpha} \,.
    \end{equation*}
    Upon substitution and integration, we find for $s>\alpha$
    \begin{equation*}
        z(s) = z(s_0) + \int^s_{s_0} \sqrt{1 - \alpha^2 t^{-2}} \, t^{-\alpha} dt
    \end{equation*}
    and we can plot the resulting surface of revolution, see Figure \ref{fig:cusps}.
    We refer the reader interested in Ricci flow on hyperbolic cusps to the works of Ji--Mazzeo--Sesum \cite{JMS09}, Topping \cite{ToppingCusp} and Topping--Yin \cite{ToppingYinCusp}.
\end{ex}

\newpage
\bibliographystyle{alpha}
\bibliography{bibliography}

\end{document}